\documentclass[pdflatex,sn-mathphys-num]{sn-jnl}

\usepackage{amsmath,amssymb}

\RenewDocumentCommand{\abstracthead}{s m}{%
  \noindent\textsc{#2.}\enspace\ignorespaces}

\theoremstyle{thmstylethree}
\newtheorem{example}{Example}
\theoremstyle{thmstyletwo}
\newtheorem{remark}[example]{Remark}

\newcommand{\E}{\mathbb E}
\newcommand{\N}{\mathbb N}
\newcommand{\Z}{\mathbb Z}
\newcommand{\Tor}{\mathbb T}
\newcommand{\one}{\mathbf 1}

\begin{document}

\title[Scaled Enflo type and Enflo type]
{Scaled Enflo type is inequivalent to Enflo type in general metric spaces}
\hypersetup{pdftitle={Scaled Enflo type is inequivalent to Enflo type in general metric spaces},
  pdfauthor={Zhiyao Fang, Ying Xu, Wenwen Zhang, Pingru Duan, and Qi Liu}}

\author[1]{\fnm{Zhiyao} \sur{Fang}}
\email{fzy73@stu.aqnu.edu.cn}

\author[1]{\fnm{Ying} \sur{Xu}}
\email{Y26220046@stu.aqnu.edu.cn}

\author[1]{\fnm{Wenwen} \sur{Zhang}}
\email{Y26220004@stu.aqnu.edu.cn}

\author[1]{\fnm{Pingru} \sur{Duan}}
\email{060125101@stu.aqnu.edu.cn}

\author*[1]{\fnm{Qi} \sur{Liu}}
\email{liuq67@aqnu.edu.cn}

\affil[1]{%
  \orgdiv{School of Mathematics and Statistics},
  \orgname{Anqing Normal University},
  \orgaddress{\city{Anqing}, \postcode{246133}, \state{Anhui}, \country{China}}
}

\abstract{The question whether scaled Enflo type implies Enflo type in general metric spaces was posed in [Bull. London Math. Soc. \textbf{39} (2007), 493--498, Remark~1]. The scale bound for Banach spaces was improved in [Extracta Math. \textbf{25} (2010), 151--164]. For each \(p>1\), we construct a compact path-connected counterexample with zero scaled Enflo type \(p\) constant and infinite Enflo type \(p\) constant, using coordinate paths and cyclic interval maps to compute the optimal scaled constant in every dimension and at every even scale.}

\maketitle

\section{Introduction}\label{sec:introduction}

Enflo type is a metric analogue of Rademacher type. Its defining inequality compares the antipodal distances of a cube in a metric space to the lengths of its edges. Mendel and Naor \cite{MN} introduced scaled Enflo type, in which the cube is replaced by a discrete torus and the comparison uses jumps of half a period. They showed that scaled Enflo type and Rademacher type agree for Banach spaces. They also observed that Enflo type implies scaled Enflo type for every metric space, and asked whether the converse holds \cite[Remark~1]{MN}. The question for general metric spaces was also recorded by Prassidis and Weston \cite[after Definition~4.3]{PW}.

For Banach spaces and \(1\le p\le 2\), the equivalence follows by combining \cite[Theorem~1.1]{MN} with the theorem of Ivanisvili, van Handel and Volberg \cite[Theorem~1.1]{IVV} that Rademacher type and Enflo type coincide. Giladi and Naor \cite[Theorem~1.2]{GN} improved the upper bound on the required scale in the Banach space setting. We compute the optimal scaled constant on a compact snowflaked subset of \(\ell_1\). The formula gives a negative answer to Remark~1 of \cite{MN} and determines the least order of growth of the scale on this example.

For \(p>0\), let \(E_p(M;n)\) denote the smallest constant \(A\ge 0\) such that every \(g:\{-1,1\}^n\to M\) satisfies
\begin{equation}\label{eq:enflo}
 \E_\varepsilon d\bigl(g(\varepsilon),g(-\varepsilon)\bigr)^p
 \le A^p\sum_{j=1}^n \E_\varepsilon
 d\bigl(g(\varepsilon),g(\varepsilon^{(j)})\bigr)^p.
\end{equation}
Here \(\varepsilon\) is uniform and \(\varepsilon^{(j)}\) is obtained by flipping its \(j\)-th sign. The Enflo type \(p\) constant is \(E_p(M)=\sup_n E_p(M;n)\). The sequence \(E_p(M;n)\) is nondecreasing because a cube map can be extended by ignoring extra coordinates.

For an even positive integer \(m\), write \(\Tor_m^n=(\Z/m\Z)^n\) and \(h=m/2\). Let \(S_p(M;n,m)\) denote the smallest \(S\ge 0\) such that
\begin{equation}\label{eq:scaled}
 \E_x d\bigl(f(x+h\one),f(x)\bigr)^p
 \le S^p m^p \sum_{j=1}^n \E_x d\bigl(f(x+e_j),f(x)\bigr)^p
\end{equation}
for all \(f:\Tor_m^n\to M\). Here \(x\) is uniform on \(\Tor_m^n\), \(e_j\) is the \(j\)-th coordinate vector and \(\one=(1,\ldots,1)\). In \cite[(1.3)]{MN} the jump is written \(h\varepsilon\). Since \(h=-h\) modulo \(m\), this jump equals \(h\one\) for all signs. Thus the Mendel--Naor constant is
\[
 \tau_p(M)=\sup_{n\ge 1}\inf_{m\in 2\N} S_p(M;n,m).
\]
Any constant strictly above this supremum admits a choice of \(m\) in each dimension. The infimum in \(m\) may be zero even when no individual scale gives a zero constant. At \(m=2\), the two finite-dimensional constants satisfy \(2S_p(M;n,2)=E_p(M;n)\). For \(0<p\le 1\), the subadditivity of \(t^p\) together with the coordinate path on the cube gives \eqref{eq:enflo} with \(A=1\) in every metric space. The separation therefore concerns \(p>1\).

\section{A compact counterexample with exact constants}\label{sec:snowflake}

\begin{example}\label{ex:exact}
Let \(p>1\), let \(1/p<\alpha<1\), and put \(q=\alpha p\). Equip the compact box
\[
 M_\alpha=\prod_{i=1}^\infty [0,2^{-i}]\subset\ell_1
\]
with the metric \(d_\alpha(u,v)=\|u-v\|_1^\alpha\). For all \(n\ge 1\) and \(m\in 2\N\),
\begin{equation}\label{eq:exact}
 S_p(M_\alpha;n,m)^p=2^{-q}n^{q-1}m^{q-p}.
\end{equation}
In particular, \(\tau_p(M_\alpha)=0\) and \(E_p(M_\alpha)=\infty\).
\end{example}

\begin{proof}
The subadditivity of \(t^\alpha\) gives the triangle inequality for \(d_\alpha\). This metric induces the product topology because the \(\ell_1\) tails on the box are uniformly bounded by \(\sum_{i>r}2^{-i}\). Thus \(M_\alpha\) is compact. Its line segments give continuous paths.

Fix \(f:\Tor_m^n\to M_\alpha\). Starting at \(x\), take \(h\) positive steps in each coordinate, in order, to reach \(x+h\one\) in \(L=nh\) steps. Denote the images of the successive vertices by \(u_0,\ldots,u_L\) and set \(b_s=\|u_s-u_{s-1}\|_1\). By the triangle inequality and H\"older's inequality,
\[
 d_\alpha(u_L,u_0)^p
 \le \left(\sum_{s=1}^L b_s\right)^q
 \le L^{q-1}\sum_{s=1}^L b_s^q .
\]
When averaged over \(x\), the sum contributes \(h\) copies of the edge expectation in each direction by translation invariance. Dividing the resulting coefficient \(hL^{q-1}\) by \(m^p\) gives the upper bound in \eqref{eq:exact}.

For the lower bound, for \(t\in\Z/m\Z\) let \(b(t)\) be the indicator vector in \(\{0,1\}^{m}\) of \(\{t,t+1,\ldots,t+h-1\}\). Moving \(t\) by one replaces one element of the set, and moving it by \(h\) gives its complement. Consequently,
\[
 \|b(t+1)-b(t)\|_1=2,\qquad \|b(t+h)-b(t)\|_1=m.
\]
Define \(f(x)\) by concatenating \(b(x_1),\ldots,b(x_n)\), multiplying by \(c=2^{-nm}\) and adjoining zeros. Since \(c\le 2^{-i}\) for \(i\le nm\), the map takes values in \(M_\alpha\). Its \(\ell_1\) distances on a coordinate edge and on a half-period diagonal are \(2c\) and \(nmc\), respectively. Substitution in \eqref{eq:scaled} gives
\[
 S_p(M_\alpha;n,m)^p
 \ge \frac{(nmc)^q}{m^p n(2c)^q}
 =2^{-q}n^{q-1}m^{q-p}.
\]
Since \(q<p\), the right side tends to zero as \(m\to\infty\) at each fixed \(n\). At \(m=2\), the formula yields \(E_p(M_\alpha;n)^p=n^{q-1}\), which tends to infinity.
\end{proof}

The growth of the ordinary Enflo constants is consistent with the snowflake relation for Enflo type exponents in \cite[Lemma~2.1(ii)]{AB}. Formula \eqref{eq:exact} also gives the scale needed to keep \(S_p(M_\alpha;n,m)\) bounded as \(n\) grows. For a fixed positive bound on \(S_p\), the least admissible even scale has order \(n^{(q-1)/(p-q)}\). For example, \(q=(p+1)/2\) gives \(S_p(M_\alpha;n,2n)=1/2\).

\begin{remark}\label{rem:prescribed-scales}
Fix \(p>1\) and positive even integers \(m_n\). The implication
\(\sup_n S_p(M;n,m_n)<\infty\Rightarrow E_p(M)<\infty\)
holds for every metric space \(M\) exactly when \((m_n)\) has a bounded subsequence. If \(m_n\to\infty\), a compact path-connected counterexample can satisfy \(S_p(M;n,m_n)\to0\).

To see the first direction, assign opposite signs to the two halves of \(\Z/m\Z\), and compose any cube map with this sign map in each coordinate. A half-period jump reverses all signs, and a unit step flips its sign with conditional probability \(2/m\) in either half. Thus
\[
 E_p(M;n)^p\le 2m^{p-1}S_p(M;n,m)^p.
\]
Since \(E_p(M;n)\) is nondecreasing, bounded scales on an infinite subsequence suffice. The same inequality forces \(m_n^{p-1}S_p(M;n,m_n)^p\to\infty\) whenever \(E_p(M)=\infty\).

This divergence can be arbitrarily slow. Given \(a_n\ge1\) tending to infinity, choose \(N_k\) so that \(a_n\ge k\) for \(n\ge N_k\), where \(k\ge2\). Choose an integer \(r_k\) large enough that \(q_k=1+1/r_k<p\) and \((nm_n)^{q_k-1}\le2\) for \(n<N_k\). Put \(D_k=k^{r_k}\). On \(X_k=[0,1]^{D_k}\) set
\[
 d_k(u,v)^p=\phi_k(\|u-v\|_1), \qquad \phi_k(t)=\max\{t,t^{q_k}\}.
\]
The metric \(d_k\) is the maximum of two snowflake metrics. The vertex cube yields \(E_p(X_k)^p\ge D_k^{q_k-1}=k\). On a coordinate path of \(L=nm/2\) steps, write \(b_s\) for the \(\ell_1\) step lengths. By convexity and \(\phi_k(Lt)\le L^{q_k}\phi_k(t)\), the \(p\)-th power of the \(d_k\) distance between the endpoints is at most \(L^{q_k-1}\sum_s\phi_k(b_s)\). It is also at most \(k\sum_s b_s\le k\sum_s\phi_k(b_s)\), since the \(\ell_1\) endpoint distance is bounded by both \(D_k\) and \(\sum_s b_s\), and \(t\le\phi_k(t)\le kt\) on \([0,D_k]\). Averaging over the starting vertex counts \(m/2\) edges in each direction. Dividing by \(m\) gives
\[
 m^{p-1}S_p(X_k;n,m)^p\le
 \min\bigl\{2^{-q_k}(nm)^{q_k-1},\,k/2\bigr\}.
\]
At \(m=m_n\) this is at most \(a_n\), using the first entry for \(n<N_k\) and the second for \(n\ge N_k\). Equip \(M=\prod_{k\ge2}X_k\) with the weighted \(\ell_p\) metric whose \(p\)-th power is \(\sum_{k\ge2}2^{-k}d_k^p/(kD_k)\). The summable diameter bound gives the product topology, hence compactness and path connectedness. Summing the factor inequalities yields \(m_n^{p-1}S_p(M;n,m_n)^p\le a_n\). Fixing the other coordinates embeds each factor up to a constant rescaling, so \(E_p(M)^p\ge k\) for every \(k\). In particular, when \(m_n\to\infty\), the choice \(a_n=m_n^{(p-1)/2}\) gives \(S_p(M;n,m_n)\to0\).
\end{remark}

\backmatter

\section*{Acknowledgments}
Thanks to all the members of the Functional Analysis Research team of the College of Mathematics and Statistics of Anqing Normal University for their discussion and correction of the difficulties and errors encountered in this paper.

\end{document}